\documentclass[a4paper, 11pt]{amsart}

\title[Riemann--Hilbert problems for flopping contractions]
{Riemann--Hilbert problems for flopping contractions}
\author{Naoki Koseki}
\date{}
\address{The University of Liverpool, Mathematical Sciences Building, Liverpool, L69 7ZL, UK.}
\email{koseki@liverpool.ac.uk}

\dedicatory{Dedicated to Professor Alexey Bondal on the occasion of his 65-th birthday}

\makeatletter
 
  \@addtoreset{equation}{section}
 \makeatother

\usepackage{amsmath, amssymb, amsthm, amscd, comment, mathtools, color}
\usepackage{todonotes}
\usepackage[frame,cmtip,curve,arrow,matrix,line,graph]{xy}
\usepackage[mathscr]{euscript}
\usepackage{mathrsfs}
\usepackage{tikz}
\usepackage{tikz-cd}
\usetikzlibrary{intersections, calc}

\theoremstyle{plain}
\newtheorem{thm}{Theorem}[section]
\newtheorem{prop}[thm]{Proposition}
\newtheorem{def-prop}[thm]{Definition-Proposition}
\newtheorem{lem}[thm]{Lemma}

\newtheorem*{thm*}{Theorem}

\theoremstyle{definition}
\newtheorem{defin}[thm]{Definition}
\newtheorem{prob}[thm]{Problem}

\newtheorem*{ACK}{Acknowledgements}
\newtheorem*{AI}{AI disclosure}

\theoremstyle{remark}
\newtheorem{rmk}[thm]{Remark}

\newtheorem{assump}[thm]{Assumption}

\DeclareMathOperator{\ch}{ch}

\DeclareMathOperator{\Spec}{Spec}
\DeclareMathOperator{\id}{id}

\newcommand{\bA}{\mathbb{A}}
\newcommand{\bP}{\mathbb{P}}
\newcommand{\bC}{\mathbb{C}}

\newcommand{\bQ}{\mathbb{Q}}
\newcommand{\bR}{\mathbb{R}}
\newcommand{\bS}{\mathbb{S}}
\newcommand{\bT}{\mathbb{T}}
\newcommand{\bZ}{\mathbb{Z}}
\newcommand{\bH}{\mathbb{H}}

\newcommand{\mcA}{\mathcal{A}}
\newcommand{\mcB}{\mathcal{B}}

\newcommand{\mcD}{\mathcal{D}}

\newcommand{\mcH}{\mathcal{H}}

\newcommand{\mcO}{\mathcal{O}}

\newcommand{\mcV}{\mathcal{V}}
\newcommand{\mcW}{\mathcal{W}}

\newcommand{\fR}{{\mathfrak R}}

\newcommand{\fU}{{\mathfrak U}}

\newcommand{\fX}{{\mathfrak X}}

\DeclareMathOperator{\Hom}{Hom}

\DeclareMathOperator{\Coh}{Coh}
\DeclareMathOperator{\Supp}{Supp}

\DeclareMathOperator{\Image}{Im}
\DeclareMathOperator{\Real}{Re}

\DeclareMathOperator{\GW}{GW}

\DeclareMathOperator{\Stab}{Stab}
\DeclareMathOperator{\cl}{cl}

\DeclareMathOperator{\pt}{pt}

\DeclareMathOperator{\Li}{Li}

\DeclareMathOperator{\red}{red}
\DeclareMathOperator{\aff}{aff}

\begin{document}
\maketitle

\begin{abstract}
We solve the Riemann--Hilbert problem associated to the Donaldson--Thomas theory for an arbitrary flopping contraction.  Using the solution, we construct a tau function on the space of Bridgeland stability conditions. 
\end{abstract}

\setcounter{tocdepth}{1}
\tableofcontents

\section{Introduction} \label{sec:intro}
\subsection{Main results}
Motivated by Kontsevich--Soibelman's wall-crossing formula \cite{ks11} and Frobenius manifolds associated to the Gromov--Witten (GW) theory \cite{duv96, duv99, ksaito83, st08}, Bridgeland \cite{DTRH, geomDT, DTRHtau, britwistor} initiated a program of encoding geometric structures on the space of stability conditions associated to the Donaldson--Thomas (DT) theory on a Calabi--Yau three category. 
A conjectural approach to this program is to solve a \textit{Riemann--Hilbert (RH) type problem} for each stability condition. The resulting geometric structure on the space of stability conditions is called a \textit{Joyce structure}. 
Roughly speaking, for a given stability condition $\sigma$, a Riemann--Hilbert problem seeks for a piecewise holomorphic map 
\[
\Psi_\sigma \colon \bC^* \to (\bC^*)^n
\]
whose jumping behaviours are controlled by the DT invariants counting $\sigma$-semistable objects. Here, $n > 0$ is the rank of the numerical Grothendieck group of a Calabi--Yau three category. 

In the context of algebraic geometry, the case of the resolved conifold has been studied extensively \cite{ap, astt23, DTRHcon}. 
The purpose of this paper is to extend the result to an arbitrary flopping contraction:  

\begin{thm}[Theorem \ref{thm:DTRHsol}]
The Reimann--Hilbert problem associated to a flopping contraction has a unique solution. 
\end{thm}

As indicated in \cite{geomDT}, the solution in this case is obtained by superposing copies of the solution for the resolved conifold. 
Note that Alexandrov--Pioline \cite{ap} has also obtained a similar result via a different approach.  

As we vary stability conditions, we obtain a faimly of solutions 
\[
\Psi \colon \Stab(X) \times \bC^* \to (\bC^*)^n. 
\]
Following ideas of \cite{DTRHcon, DTRHtau}, we will also show that the above family of solutions can be encoded by a (locally defined) single function, called a \textit{tau function} (see Proposition \ref{prop:taufct}): 
\[
\tau \colon \Stab(X) \times \bC^* \to \bC^*. 
\]
Significantly, the asymptotic expansion of the tau function, as $t \in \bC^*$ approaches to zero, recovers the positive degree part of the generating function of the GW invariants (Theorem \ref{thm:tauasymp}).  
Furthermore, we will show that: 

\begin{thm}[Theorem \ref{thm:globalconnection}]
Let $X$ be a flopping contraction. Then there exists a line bundle with a flat connection $(L, \nabla)$ on the space $\Stab_{\leq 1}(X)$ whose non-zero flat section gives rise to a tau function. 
\end{thm}
The existence of such a line bundle with a flat connection is expected in Physics \cite{ampp, app, clt, cpt}, see \cite{astt23, DTRHtau} for mathematical discussions. 

\begin{rmk}
More generally, Theorems \ref{thm:DTRHsol} and \ref{thm:globalconnection} hold for any Calabi--Yau threefolds satisfying a certain finiteness assumption (Assumption \ref{assump:BPS}). 
\end{rmk}

As an application, we observe that the space of stability conditions equipped with the tau function can be used to distinguish flopping contractions in many cases. Recall that a flopping contraction $X \to \Spec R$ of an irreducible curve has an invariant called a \textit{length} $1 \leq l_X \leq 6$. When the length is one, there is another invariant called a \textit{width} $k_X$. See Section \ref{sec:flop} for more details. 
Recall also that the space of (normalized) stability conditions on a flopping contraction has a structure of a covering map: 
\[
\pi \colon \Stab_n(X) \to M_X, 
\]
see Theorem \ref{thm:stabflop}. Note that $M_X \cong M_Y$ for any flopping contractions $X$ and $Y$. Therefore, the space of stability conditions itself is not enough to distinguish two non-isomorphic flopping contractions. However, we will prove: 
\begin{thm}[Theorem \ref{thm:tauflop}]
Let $X \to \Spec R$ and $Y \to \Spec S$ be flopping contractions of irreducible rational curves. Assume that $(M_X, \tau_X)$ and $(M_Y, \tau_Y)$ are isomorphic. Then the following assertions hold: 
\begin{enumerate}
\item We have $l_X=l_Y$. 
\item Assume further that $l_X=l_Y=1$. Then we also have $k_X=k_Y$. 
\end{enumerate}
\end{thm}

\subsection{Plan of the paper}
The paper is organized as follows. In Section \ref{sec:DTRH}, we construct solutions to the Riemann--Hilbert problems for Calabi--Yau threefolds satisfying certain finiteness assumptions. 
In Section \ref{sec:tau}, we construct tau functions and line bundles with flat connections. 
In Section \ref{sec:flop}, we apply the results in the previous sections to the case of flopping contractions. 
In Appendix \ref{app:DTRH}, we recall basic notions in Riemann--Hilbert problems. 
In Appendix \ref{app:stab}, we briefly recall the theory of Bridgeland stability conditions. 
In Appendix \ref{app:chi-indep}, we recall known results about the $\chi$-independence of BPS invariants, which play a key role in this paper. 

\begin{ACK}
I would like to thank Tom Bridgeland, Yuki Hirano, and Michael Wemyss for related discussions. 

This work was partially supported by the Engineering and Physical Sciences Research Council [EP/Y009959/1]. 
\end{ACK}

\begin{AI}
I did not use any AI tools in this work. 
\end{AI}


\section{Riemann--Hilbert problems} \label{sec:DTRH}

\subsection{BPS invariants} 
Let $X$ be a Calabi--Yau threefold. We fix the lattice $\Gamma \coloneqq H_2(X, \bZ) \oplus H_0(X, \bZ)$, equipped with a trivial bilinear pairing $\langle , \rangle=0$. 
Let $\{\beta_1, \cdots, \beta_m\} \subset H_2(X, \bZ)$ be a basis, and $\delta \coloneqq [\pt] \in H_0(X, \bZ)$ be the class of a point. 

We denote by $\Omega(\gamma) \in \bQ$ the BPS invariant counting $\sigma$-semistable objects of class $\gamma \in \Gamma$  for a stability condition $\sigma \in \Stab_{\leq 1}(X)$ \cite{js}, see Appendix \ref{app:chi-indep} for more details.  

In this paper, we always assume that the BPS invariants satisfy the following properties: 
\begin{assump} \label{assump:BPS}
\begin{enumerate}
\item $n_\beta\coloneqq\Omega(\beta, m\delta)=\Omega(\beta, m'\delta)$ for any $\beta \in H_2(X, \bZ)$ and $m, m' \in \bZ$, 
\item there are finitely many classes $\beta \in H_2(X, \bZ)$ such that $n_\beta \neq 0$. 
\end{enumerate}
\end{assump}
As we will review in Appendix \ref{app:chi-indep}, the assumption (1) is known to hold in many cases including all projective Calabi--Yau threefolds. 
On the other hand, the assumption (2) puts a strong constraint on $X$ and does not hold in general. 

Note that, by \cite[Equation (6.20)]{js}, we have 
\[
n_0 = \Omega(0, m) = -\chi_X
\]
for any $m \in \bZ \setminus \{0\}$. 

\subsection{BPS structures}


Let $\sigma$ be a stability condition with central charge $Z \colon \Gamma \to \bC$. 
Then the data $(\Gamma, Z, \Omega)$ defines a BPS structure. 
We call the doubled BPS structure $(\Gamma_D, Z, \Omega)$ \textit{the BPS structure associated to $(X, \sigma)$} (see Subsection \ref{app:BPSstr} for the definitions of BPS structures and their double). 

We shall describe the set of active rays for the BPS structure $(\Gamma_D, Z, \Omega)$. 
We use the notations  
\[
v_\beta \coloneqq \frac{Z(\beta)}{2\pi i}, \quad w \coloneqq \frac{Z(\delta)}{2\pi i}
\]
for $\beta \in H_2(X, \bZ)$. 
Let us introduce sets $B_+$, $B_0$, and $B$ as follows: 
\begin{align*}
&B_+ \coloneqq \{\beta \in H_2(X, \bZ) : \Image(v_\beta/w) >0, n_\beta \neq 0 \}, \\ 
&B_0 \coloneqq \{ 
\beta \in H_2(X, \bZ) :  v_\beta/w \in \bR_{>0}, n_\beta \neq 0 
\}, 
\end{align*}
and $B\coloneqq B_+ \cup B_0$. 

We put 
\begin{equation} \label{eq:rays}
\ell_{\beta, n} \coloneqq \bR_{>0} \cdot (v_\beta+nw), \quad 
\ell_{\infty}\coloneqq \bR_{>0} \cdot w. 
\end{equation}
Then, the set of all active rays is 
$\{\pm \ell_{\beta, n}, \pm \ell_{\infty} \}_{n \in \bZ, \beta \in B}$. 
Note that we may have $\ell_{\beta, n}=\ell_{\beta', n'}$ for $(\beta, n) \neq (\beta', n')$.

\subsection{Base functions}
Let $F(z | \omega_1, \omega_2)$ and $G(z | \omega_1, \omega_2)$ be functions defined in \cite[Equations (24), (27)]{DTRHcon}. 
We will also use the following auxiliary functions: 
\begin{align*}
Q_F(v, w, t) &\coloneqq
\frac{w}{2\pi i t} \cdot \Li_2(e^{2\pi i v/w})
	-\frac{1}{2}\log(1-e^{2\pi i v/w}) 
	-\frac{\pi i}{12}\cdot\frac{t}{w}, \\
Q_G(v, w, t) &\coloneqq
\frac{w}{2(\pi i)^2 t} \cdot \Li_3(e^{2\pi i v/w})
	-\frac{v}{2\pi i t} \cdot \Li_2(e^{2\pi i v/w}) \\
&\quad +\frac{1}{4\pi i} \cdot \Li_2(e^{2\pi i v/w})
	+\frac{v}{2w}\cdot \log(1-e^{2\pi iv/w})  
	+\frac{\pi i}{12} \cdot \frac{vt}{w^2},  
\end{align*}
where $\Li_k(x)=\sum_{n \geq 1} \frac{x^n}{n^k}$ is the polylogarithm for $k \in \bZ$. 

\begin{rmk} \label{rmk:QFGBr}
Our function $Q_F$ agrees with the one defined in \cite[Page 427]{DTRHcon} when we set  $z=v, \omega_1=w, \omega_2=-t$. For the function $Q_H$ in \textit{loc. cit.}, we have a relation 
\[
Q_H(v| w, -t) = Q_G(v, w, t)-Q_G(0, w, t). 
\]
\end{rmk}

\begin{defin}
We define functions $B_0$ and $D_0$ as follows: 
\begin{align*}
&B_0(v, w, t) \coloneqq 
F(v | w, -t)^{-1} \cdot e^{-Q_F(v, w, t)}, \\
&D_0(v, w, t) \coloneqq 
G(v | w, -t)^{-1} \cdot e^{-Q_G(v, w, t)}. 
\end{align*}
For an integer $n \in \bZ$, we then define functions $B_n$ and $D_n$ as follows: 
\begin{align*}
&B_n(v, w, t)\coloneqq 
B_0(v+nw, w, t), \\
&D_n(v, w, t)\coloneqq 
D_0(v+nw, w, t) \cdot B_0(v+nw, w, t)^n . 
\end{align*}

\end{defin}

For a point $(v, w) \in (\bC^*)^2$ and an integer $n \in \bZ$, we let  
\[
\mcH(n) \coloneqq \{z \in \bC^* : z=ab \text{ with } a \in \ell_n \text{ and } \Real(b)>0 \}
\]
denote the half plane centered at the ray $\ell_n\coloneqq \bR_{>0}\cdot (v+nw)$. 
We also put 
\begin{equation} \label{eq:Vn}
\mcV(n) \coloneqq \mcH(n-1) \cup \mcH(n), 
\end{equation}
and $\Sigma(n)$ denotes the convex open sector spanned by the rays $\ell_{n-1}$ and $\ell_n$. 

\begin{lem} \label{lem:BDasymp}
Fix $(v, w) \in (\bC^*)^2$ with $\Image(v/w) > 0$. 
Then the functions $B_0$ and $D_0$ are everywhere non-vanishing holomorphic functions on the domain $\mcV(0)$. 
Moreover, they satisfy the following properties: 
\begin{enumerate}
\item We have 
\[
B_0(v, w, t) \to 1, \quad 
D_0(v, w, t) \to 1 
\]
as $t \to 0$ in any closed subsector of the domain $\mcV(0)$. 
\item There exists $k>0$ such that 
\[
|t|^{-k} < 
|B_0(v, w, t)|, |D_0(v, w, t)| 
< |t|^k
\]
for any $t$ in any closed subsector of $\mcV(0)$ with $|t| \gg 0$. 
\end{enumerate}
\end{lem}
\begin{proof}
The assertion holds by the proof of \cite[Theorem 5.2]{DTRHcon}. 
\end{proof}

\begin{thm}
Fix a point $(v, w) \in (\bC^*)^2$ with $\Image(v/w)>0$. 
\begin{enumerate}
\item The functions $B_n$ and $D_n$ satisfy the following properties: 
\begin{align} 
\label{eq:diffBn}
&B_{n+1}(v, w, t)=B_{n}(v, w, t) \cdot (1-xq^n),  \\
\label{eq:diffDn}
&D_{n+1}(v, w, t)=D_{n}(v, w, t) \cdot (1-xq^n)^n 
\end{align}
on the region $\mcH(n)$, where we put 
\[
x\coloneqq \exp(-2\pi iv/t), \quad 
q\coloneqq \exp(-2\pi iw/t ). 
\]

\item On the region $-i \cdot \Sigma(0)$, they also satisfy the following reflection relations: 
\begin{align}
\label{eq:reflB}
&B_0(v, w, t) \cdot B_0(v, w, -t)
=\prod_{n \geq 0} (1-xq^n)^{-1} \cdot \prod_{n \geq 1}(1-x^{-1}q^n), \\
\label{eq:reflD}
&D_0(v, w, t) \cdot D_0(v, w, -t)
=\prod_{n \geq 0} (1-xq^n)^{-n} \cdot \prod_{n \geq 1}(1-x^{-1}q^n)^{-n}. 
\end{align}
\end{enumerate}
\end{thm}
\begin{proof}
The assertions follow from \cite[Proposition 5.1]{DTRHcon}. 
\end{proof}

\subsection{Solutions} \label{sec:sol}
Now, we are ready to describe a solution to Problem \ref{prob:RH} for the BPS structure associated to $(X, \sigma)$. 
Let $\mcH \subset \bC^*$ be the half plane defined by 
\[
\mcH \coloneqq \{z \in \bC^* : \Image(z/w) >0 \}. 
\]
Let $\ell \subset \mcH$ be any non-active ray. 
For any active class $\beta \in B$, there exists a (unique) $k(\beta) \in \bZ$ such that the ray $\ell$ is contained in the accute sector bounded by $\ell_{\beta, k(\beta)-1}$ and $\ell_{\beta, k(\beta)}$. 
For each $i=1, \cdots, m$, we define a function $\Psi_{\ell, \beta^{\vee}_i} \colon \bH_\ell \to \bC^*$ as follows: 
\begin{equation} \label{eq:defBj}
\Psi_{\ell, \beta^\vee_i}(t) \coloneqq \prod_{\beta \in B} 
B_{k(\beta)}(v_\beta, w, t)^{n_\beta \cdot \langle \beta^\vee_i, \beta \rangle}. 
\end{equation}
We also define a function $\Psi_{\ell, \delta^\vee} \colon \bH_\ell \to \bC^*$ as follows: 
\begin{equation} \label{eq:defD}
\Psi_{\ell, \delta^\vee}(t) \coloneqq D_{0}(0, w, t)^{-\frac{\chi_X}{2}} \cdot \prod_{\beta \in B}D_{k(\beta)}(v_\beta, w, t)^{n_\beta}. 
\end{equation} 
Finally, we define functions $\Psi_{-\ell, \gamma^\vee}(t)$ by the property (\ref{appeq:refl}).

\begin{thm} \label{thm:DTRHsol}
Let $(X, \sigma)$ be a pair of a Calabi--Yau threefold and a stability condition satisfying Assumption \ref{assump:BPS}. 
Then the functions defined in (\ref{eq:defBj}) and (\ref{eq:defD}) 
give a set of solutions to Problem \ref{prob:RH} for the BPS structure associated to the pair $(X, \sigma)$. 
\end{thm}
\begin{proof}
For a non-active ray $\ell \subset \bC^*$ and a null class $\gamma \in \Gamma$, we set $\Psi_{\ell, \gamma} \coloneqq 1$. 
For classes $\beta^\vee$ with $\beta \in B$ and $\delta^\vee$, we use the funcions as in (\ref{eq:defBj}) and (\ref{eq:defD}). 

Firstly, the functions are holomorphic and nowhere vanishing on $\bH_\ell$ by Lemma \ref{lem:BDasymp}. 
Secondly, the conditions (RH2) and (RH3) also hold by the same lemma.  
It remains to check the condition (RH1). Let $\Delta \subset \bC^*$ be any accute open sector with non-active boundary rays $\ell_1, \ell_2$ (taken in the clockwise order). 

First assume that $\Delta$ does not contain the rays $\pm\ell_\infty$. Equivalently, this means that there are only finitely many active rays contained in $\Delta$. We may assume that it contains only one active ray $\ell_a$. Then there is a non-empty subset $\{\alpha_1, \cdots, \alpha_p\} \subset B$ and integers $k_j \in \bZ$ such that 
\begin{equation} \label{eq:ella}
Z(\beta+k\delta) \in \ell_a \Longleftrightarrow 
(\beta, k) \in \{(\alpha_j, k_j) : j=1, \cdots, p\}. 
\end{equation}
With these notations, the BPS automorphism $\bS(\Delta)=\bS(\ell_a)$ acts on the twisted characters $x_{\gamma^\vee}$ as follows: 
\begin{equation*}
\bS(\ell_a)^*(x_{\gamma^\vee})=x_{\gamma^\vee} \cdot 
\prod_{j=1}^p (1-x_{(\alpha_j+k_j\delta)})^{n_{\alpha_j}\langle \gamma^{\vee}, \alpha_j+k_j\delta \rangle}. 
\end{equation*}
Therefore, we have 
\begin{equation} \label{eq:BPSauto-case1}
\bS(\ell_a) \circ \Psi_{\ell_1, \beta_i^\vee}(t)=
\Psi_{\ell_1, \beta_i^\vee}(t)\cdot\prod_{j=1}^{p}(1-x_jq^{k_j})^{n_{\alpha_j}\langle\beta^\vee_i, \alpha_j \rangle}
\quad \text{ for any } i=1, \cdots, m, 
\end{equation} 
where we put 
\[
x_j \coloneqq 
\exp(-2\pi i v_{\alpha_j}/t), 
\quad q \coloneqq 
\exp(-2\pi iw/t). 
\]
On the other hand, by (\ref{eq:ella}), 
we can write the function (\ref{eq:defBj}) for $\ell=\ell_1, \ell_2$ as follows (note that we have $k(\alpha_j)=k_j$ for any $j=1, \cdots, p$ by definition): 
\begin{equation} \label{eq:wc-case1}
\begin{aligned}
&\Psi_{\ell_1, \beta_i^\vee}(t)=
\prod_{j=1}^p B_{k_j}(v_{\alpha_j, w, t})^{n_{\alpha_j}\langle \beta^\vee_i, \alpha_j \rangle} 
\cdot \prod_{\beta \in B \setminus \{\alpha_j\}_{j=1}^p} B_{k(\beta)}(v_\beta, w, t)^{n_\beta\langle \beta^\vee_i, \beta \rangle}, \\
&\Psi_{\ell_2, \beta_i^\vee}(t)=
\prod_{j=1}^p B_{k_j+1}(v_{\alpha_j, w, t})^{n_{\alpha_j}\langle \beta^\vee_i, \alpha_j \rangle} 
\cdot \prod_{\beta \in B \setminus \{\alpha_j\}_{j=1}^p} B_{k(\beta)}(v_\beta, w, t)^{n_\beta\langle \beta^\vee_i, \beta \rangle}. 
\end{aligned}
\end{equation}
By the equation (\ref{eq:diffBn}), we also have 
\begin{equation} \label{eq:diffBalpha}
B_{k_j+1}(v_{\alpha_j, w, t})=
B_{k_j}(v_{\alpha_j, w, t}) \cdot (1-x_jq^{k_j}). 
\end{equation}
Combining the equations (\ref{eq:BPSauto-case1}), (\ref{eq:wc-case1}), and (\ref{eq:diffBalpha}), we obtain 
\[
\Psi_{\ell_2, \beta_i^\vee}(t)=
\bS(\ell_a) \circ \Psi_{\ell_1, \beta_i^\vee}(t) \quad 
\text{ for any } i=1, \cdots m
\]
as required. A similar argument shows that the function (\ref{eq:defD}) also satisfies the required jumping condition along the ray $\ell_a$. 

Next, let us assume that $\Delta$ contains one of the rays $\pm\ell_\infty$. By (\ref{appeq:refl}), we may assume $\ell_\infty \subset \Delta$. 
In this case, for each $\beta \in B$, there exist integers $l^-(\beta) < 0 \leq l^+(\beta)$ such that 
\begin{equation*}
\pm\ell_{\beta, l} \subset \Delta \Longleftrightarrow 
\pm l \geq l^\pm(\beta). 
\end{equation*}
The BPS automorphism $\bS(\Delta)$ then acts on the function $\Psi_{\ell, \gamma^\vee}(t)$ as follows: 
\begin{equation} \label{eq:BPSauto-case2}
\begin{aligned}
&\quad\bS(\Delta) \circ \Psi_{\ell, \gamma^\vee}(t) \\
&= \Psi_{\ell, \gamma^\vee}(t)\cdot 
\prod_{k \geq 1}(1-q^k)^{-\chi_X k \langle\gamma^\vee, \delta \rangle} \\
&\quad\cdot \prod_{\beta \in B} \Big(
\prod_{l \geq l(\beta)^+}(1-x_{\beta}q^l)^{n_\beta\langle \gamma^\vee, \beta+l\delta \rangle} 
\cdot \prod_{l \geq -l(\beta)^-}(1-x_{\beta}^{-1}q^l)^{-n_\beta\langle \gamma^\vee, \beta-l\delta \rangle} \Big) 
\end{aligned}
\end{equation}
where we put 
\[
x_\beta \coloneqq \exp(-2\pi i v_\beta/t), \quad
q \coloneqq \exp(-2\pi i w/t). 
\]
For the boundary rays $\ell_1$ and $\ell_2$, the functions (\ref{eq:defBj}) and (\ref{eq:defD}) are: 
\begin{align*}
&\Psi_{\ell_1, \beta^\vee_i}(t)=\prod_{\beta \in B} 
B_{l^+(\beta)}(v_\beta, w, t)^{n_\beta\langle \beta^\vee_i, \beta \rangle}, \\
&\Psi_{\ell_2, \beta^\vee_i}(t)=\prod_{\beta \in B} 
B_{l^-(\beta)+1}(v_\beta, w, -t)^{-n_\beta\langle \beta^\vee_i, \beta \rangle}, \\
&\Psi_{\ell_1, \delta^\vee}(t) = D_{0}(0, w, t)^{-\frac{\chi_X}{2}} \cdot \prod_{\beta \in B}D_{l^+(\beta)}(v_\beta, w, t)^{n_\beta}, \\
&\Psi_{\ell_2, \delta^\vee}(t) = D_{0}(0, w, -t)^{\frac{\chi_X}{2}} \cdot \prod_{\beta \in B}D_{l^-(\beta)+1}(v_\beta, w, -t)^{-n_\beta}. 
\end{align*}
Using the relations (\ref{eq:diffBn}) and (\ref{eq:reflB}), we find that 
\begin{equation} \label{eq:diffBDelta}
\begin{aligned}
&\quad\Psi_{\ell_1, \beta^\vee_i}(t) \cdot \Psi_{\ell_2, \beta^\vee_i}(t)^{-1} \\
&=\prod_{\beta \in B} \Big( 
B_{0}(v_\beta, w, t) \cdot B_{0}(v_\beta, w, -t) \\ 
&\quad\cdot\prod_{0\leq l \leq l^+(\beta)-1}(1-x_\beta q^l) \cdot 
\prod_{0\leq l \leq -l^-(\beta)-1}(1-x_\beta^{-1} q^{l})^{-1} 
\Big)^{n_\beta\langle \beta^\vee_i, \beta \rangle} \\
&=\prod_{\beta \in B} \Big( 
\prod_{n \geq l^+(\beta)} (1-x_\beta q^n)^{-1} \cdot \prod_{n \geq l^{-}(\beta)}(1-x_\beta^{-1}q^n)
\Big)^{n_\beta\langle \beta^\vee_i, \beta \rangle}. 
\end{aligned}
\end{equation}
Comparing the equations (\ref{eq:BPSauto-case2}) and (\ref{eq:diffBDelta}), we obtain 
\[
\Psi_{\ell_1, \beta^\vee_i}(t)
=\bS(\Delta) \circ \Psi_{\ell_2, \beta_i^\vee}(t)
\]
as required. 
Similarly, using the relations (\ref{eq:diffDn}) and (\ref{eq:reflD}), we have
\begin{align*}
&\quad\Psi_{\ell_1, \delta^\vee}(t) \cdot \Psi_{\ell_2, \delta^\vee}(t)^{-1} \\
&=\Big( D_0(0, w, t) \cdot D_0(0, w, -t) \Big)^{-\frac{\chi_X}{2}} \\
&\cdot \prod_{\beta \in B} \Big( 
\prod_{n \geq l^+(\beta)} (1-x_\beta q^n)^{-n} \cdot \prod_{n \geq l^{-}(\beta)}(1-x_\beta^{-1}q^n)^{-n}
\Big)^{n_\beta\langle \beta^\vee_i, \beta \rangle} \\
&=\prod_{k \geq 1}(1-q^k)^{-\chi_Xk} 
\cdot \prod_{\beta \in B} \Big( 
\prod_{n \geq l^+(\beta)} (1-x_\beta q^n)^{-n} \cdot \prod_{n \geq l^{-}(\beta)}(1-x_\beta^{-1}q^n)^{-n}
\Big)^{n_\beta\langle \beta^\vee_i, \beta \rangle}, 
\end{align*}
which together with (\ref{eq:BPSauto-case2}) implies 
\[
\Psi_{\ell_1, \delta^\vee}(t)
=\bS(\Delta) \circ \Psi_{\ell_2, \delta^\vee}(t),
\]
completing the proof. 
\end{proof}




\section{Tau functions and line bundles with connections} \label{sec:tau}
Let $X$ be a Calabi--Yau threefold satisfying Assumption \ref{assump:BPS}. 
In this section, we construct a tau function on $\Stab_{\leq 1}(X)$ in the sense of \cite{DTRH, DTRHcon}. We will also construct a line bundle with a flat connection whose flat section is given by the tau function. 

\subsection{Local tau functions}
Let $\sigma \in \Stab_{\leq 1}(X)$ be a stability condition. Let $U \subset \Stab_{\leq 1}(X)$ be an open subset containing $\sigma$ such that the forgetful map in (\ref{eq:forg}) restricts to an isomorphism: 
\[
\pi|_U \colon U \xrightarrow{\sim} \pi(U) \subset \Hom(\Gamma, \bC). 
\]
Recall that we fix a basis $\{\beta_1, \cdots, \beta_m \} \subset H_2(X, \bZ)$ and that $\delta$ denotes the class of a point. 
Then $(v_1, \cdots, v_m, w) \in \bC^{m+1}$ gives a coordinate system on $U$, where we define 
\[
v_i \coloneqq \frac{W(\beta_i)}{2\pi i}, \quad w \coloneqq \frac{W(\delta)}{2\pi i}
\]
for $i = 1, \cdots, m$ and $\rho=(W, \mcB) \in U$. 

We can view the solutions to Problem \ref{prob:RH} derived in Theorem \ref{thm:DTRHsol} as a piecewise holomorphic function 
\begin{equation} \label{eq:solfamily}
\Psi \colon U \times \bC^* \to \bT_+. 
\end{equation}

\begin{defin}[{\cite[Subsection 2.5]{DTRHcon}}]
A \textit{tau function} for the family of solutions (\ref{eq:solfamily}) is a piecewise holomorphic function $\tau \colon U \times \bC^* \to \bC^*$ which is invariant under simultaneous rescaling of the coordinates $(v_1, \cdots, v_m, w)$ and the parameter $t$, and which satisfies the following equations: 
\begin{align}
\label{eq:vpartial}
&\frac{\partial \log \Psi_{\beta_i^\vee}}{\partial t}
=\frac{\partial \log \tau}{\partial v_i}, \\
\label{eq:wpartial}
&\frac{\partial \log \Psi_{\delta^\vee}}{\partial t}
=\frac{\partial \log \tau}{\partial w}. 
\end{align}
\end{defin}

\subsubsection{Key functions}
To describe a tau function in our setting, we use the following auxiliary function: 
\[
P(v, w, t) \coloneqq \left(\frac{w}{2\pi i t} \right)^2 \cdot \Li_3(e^{2\pi iv/w})+\frac{i \pi}{12} \cdot \frac{v}{w}. 
\]

\begin{rmk}
Let $R(z|\omega_2, \omega_1)$ be the function in \cite[Equation (69)]{DTRHcon}. Then we have a relation: 
\[
R(v | -t, w)=P(v, w, t)-P(0, w, t). 
\]
\end{rmk}

We now introduce a key function. Recall from equation (\ref{eq:Vn}) the definition of the domain $\mcV(n)$ for each integer $n \in \bZ$. To emphasise its dependence on $(v, w) \in \bC^2$, we denote it as 
\[
\mcV(n)_{v, w}=\mcV(n). 
\]
Let us introduce a subset $M_+ \subset \bC^2$ defined as follows: 
\[
M_+ \coloneqq \{(v, w) \in \bC^2 \colon \Image(v/w)>0\}. 
\]
We then define a region $\mcW(n) \subset M_+ \times \bC^*$ as follows: 
\[
\mcW(n) \coloneqq \{
(v, w, t) \colon t \in \mcV(n)_{v, w}
\}. 
\]

\begin{defin}
For an integer $n \in \bZ$, we define a function $T_n \colon \mcW(n) \to \bC^*$ as follows: 
\[
T_n(v, w, t) \coloneqq G(v+nw | -t, w) \cdot e^{P(v+nw, w, t)}. 
\]
\end{defin}

\begin{lem} \label{lem:BDderivative}
We have the relations 
\begin{align} 
\label{eq:Bpartial}
\frac{\partial}{\partial t} \log B_n(v, w, t)=\frac{\partial}{\partial v} \log T_n(v, w, t), \\
\label{eq:Dpartial}
\frac{\partial}{\partial t} \log D_n(v, w, t)=\frac{\partial}{\partial w} \log T_n(v, w, t). 
\end{align}
\end{lem}
\begin{proof}
The assertion follows from \cite[Proposition 4.2]{DTRHcon}, see also Equations (70) and (71) in \textit{loc. cit.}. 
\end{proof}

\subsubsection{An open cover} 
Take a stability condition $\rho=(v_1, \cdots, v_m, w) \in U$. Recall from (\ref{eq:rays}) the set of active rays: 
\[
\{\pm \ell_{\beta, n}, \pm\ell_{\infty} \colon \beta \in B, n \in \bZ\}, 
\]
which depends on the stability condition $\rho \in U$. 
In this subsection, we take $\sigma \in \Stab_{\leq 1}(X)$ general so that we have 
\[
\ell_{\infty} \neq \ell_{\beta, n} \neq \ell_{\beta', n'} 
\]
whenever $\beta, \beta' \in B$ are linearly independent. 

We let $J(\rho)$ denote the set of connected components of 
\[
\mcH \setminus \Big(\bigcup_{\beta \in B, n \in \bZ} \ell_{\beta, n} \Big), 
\]
where $\mcH \subset \bC^*$ is the half plane
\[
\mcH=\{z \in \bC \colon \Image(z/w) >0 \}. 
\]
By the genericity assumption on $\sigma$, we may assume that the set $J=J(\rho)$ is independent of $\rho \in U$. 
For each $j \in J$, we fix a non-active ray $\ell_j=\ell_j(\rho)$, which is at the center of the accute sector $j \subset \bC^*$. 
Then we obtain an open cover $\{U^\pm_j\}_{j \in J}$ of $U$, where we define 
\begin{equation} \label{eq:opencover}
U^\pm_{j} \coloneqq \{
(\rho, t) \in U \times \bC^* \colon t \in \bH_{\pm\ell_j(\rho)}
\}. 
\end{equation}
Recall from Section \ref{sec:sol} that, 
for each $\beta \in B$, $k(\beta) \in \bZ$ denotes the unique integer such that $\ell_j$ is contained in the accute sector bounded by the rays $\ell_{\beta, k(\beta)-1}$ and $\ell_{\beta, k(\beta)}$. 

With the above notations, we define a holomorphic function $\tau^\pm_j \colon U^\pm_j \to \bC^*$ as follows: 
\begin{equation} \label{eq:taudef}
\tau_j^\pm(v_1, \cdots, v_m, w, t) \coloneqq 
T_0(0, w, t)^{\mp\frac{\chi_X}{2}} \cdot 
\prod_{\beta \in B} T_{k(\beta)}(\pm v_\beta, w, t)^{\pm n_\beta}. 
\end{equation}

\begin{prop} \label{prop:taufct}
The function (\ref{eq:taudef}) defines a tau function for the family of solutions (\ref{eq:solfamily}). 
\end{prop}
\begin{proof}

Fix $j \in J$. 
By the reflection property (\ref{appeq:refl}), it is enough to check the required properties on the open subset $U_j^+$. It is clear that the function (\ref{eq:taudef}) is invariant under simalteneous rescaling of all variables $(v_1, \cdots, v_m, w, t)$, since so is $T_n(v, w, t)$, and since $v_\beta$ is a linear combination of $v_i$'s for each $\beta \in B$. 

For a curve class $\beta \in B$, let us write $v_\beta$ as: 
\[
v_\beta = \sum_{i=1}^m a_i(\beta) v_i. 
\]
Then we have 
\begin{equation} \label{eq:vbetacoeff}
\langle \beta_i^\vee, \beta \rangle = a_i(\beta)
=\frac{\partial v_\beta}{\partial v_i}
\end{equation}
for any $i=1, \cdots, m$. 

Now, we compute both sides of the required relation (\ref{eq:vpartial}) for each $i = 1, \cdots, m$: 
\begin{align*}
\frac{\partial}{\partial t}\log \Psi_{\beta_i^\vee}(v_1, \cdots, v_m, w, t)
&=\frac{\partial}{\partial t}\Big( 
\sum_{\beta \in B} n_\beta \cdot \langle \beta^\vee_i, \beta \rangle \cdot \log B_{k(\beta)}(v_\beta, w, t) 
\Big) \\
&=\sum_{\beta \in B} n_\beta \cdot \langle \beta^\vee_i, \beta \rangle \cdot \frac{\partial}{\partial t} \log B_{k(\beta)}(v_\beta, w, t), \\
\frac{\partial}{\partial v_i} \log \tau_{j}^+(v_1, \cdots, v_m, w, t) 
&=\frac{\partial}{\partial v_i} \Big(
-\frac{\chi_X}{2} \cdot \log T_0(0, w, t) + n_\beta \cdot \log T_{k(\beta)}(v_\beta, w, t)
\Big) \\
&=n_\beta \cdot \frac{\partial v_\beta}{\partial v_i} \cdot \frac{\partial}{\partial v_\beta} \log T_{k(\beta)}(v_\beta, w, t). 
\end{align*}
By (\ref{eq:Bpartial}) and (\ref{eq:vbetacoeff}), the relation (\ref{eq:vpartial}) holds. 

Similarly, we have 
\begin{align*}
&\quad\frac{\partial}{\partial t}\log \Psi_{\delta^\vee}(v_1, \cdots, v_m, w, t) \\
&=\frac{\partial}{\partial t}\Big( 
-\frac{\chi_X}{2} \cdot \log D_0(0, w, t) + 
\sum_{\beta \in B} n_\beta \cdot \log D_{k(\beta)}(v_\beta, w, t) 
\Big) \\
&=-\frac{\chi_X}{2} \cdot \frac{\partial}{\partial t}\log D_0(0, w, t) 
+\sum_{\beta \in B} n_\beta \cdot \frac{\partial}{\partial t} \log D_{k(\beta)}(v_\beta, w, t), \\
&\quad\frac{\partial}{\partial w} \log \tau_{j}^+(v_1, \cdots, v_m, w, t) \\
&=\frac{\partial}{\partial w} \Big(
-\frac{\chi_X}{2} \log T_0(0, w, t) + \sum_{\beta \in B} n_\beta \cdot \log T_{k(\beta)}(v_\beta, w, t)
\Big) \\
&=-\frac{\chi_X}{2} \cdot \frac{\partial}{\partial w}\log T_0(0, w, t) 
+\sum_{\beta \in B} n_\beta \cdot  \frac{\partial}{\partial w} \log T_{k(\beta)}(v_\beta, w, t). 
\end{align*}
By (\ref{eq:Dpartial}) and (\ref{eq:vbetacoeff}), we obtain the relation (\ref{eq:wpartial}). 
\end{proof}

\subsection{Asymptotic expansion and the Gromov--Witten potential}
Consider the following power series: 
\[
F_{\GW}(Q, \lambda)\coloneqq 
\sum_{\beta \geq 0, k \geq 1} 
\frac{n_{\beta}}{k}\Big( 
2\sin\Big( 
\frac{k\lambda}{2}
\Big)
\Big)^{2g-2} Q^{k\beta}. 
\]
When $X$ is a flopping contraction, the above series agrees with the generating function of the Gromov--Witten invariants.  

The power series $F_{\GW}(e^{2\pi i z}, \lambda)$ has the following asymptotic expansion for small $\lambda$ (\cite[Equation (5.7)]{ap}): 
\begin{equation}\label{eq:GWpotential}
\begin{aligned}
F_{\GW}(e^{2\pi i z}, \lambda)
&\sim\frac{\chi_X}{2} \cdot\Big( 
\frac{\zeta(3)}{\lambda^2}+\sum_{g \geq 2}\frac{B_{2g} \cdot B_{2g-2}}{2g \cdot (2g-2) \cdot (2g-2)!} \cdot \lambda^{2g-2}
\Big) \\
&\quad+\sum_{\beta>0} n_\beta \Big(
-\frac{\Li_3(e^{2\pi i z_\beta})}{\lambda^2}
+\sum_{g \geq 1} \frac{B_{2g} \cdot \Li_{3-2g}(e^{2\pi i z_\beta})}{2g \cdot (2g-2)!} \cdot \lambda^{2g-2}
\Big), 
\end{aligned}
\end{equation}
where $B_{n}$, $n \geq 0$ denote the Bernoulli numbers. 

On the other hand, the function $T_0(v, w, t)$ has the following asymptotic expansion: 
\begin{prop} \label{prop:Tasymp}
As $t \to 0$, there are the following asymptotic expansions: 
\begin{enumerate}
\item When $v \neq 0$, we have 
\[
\log T_0(v, w, t) \sim \frac{i\pi}{12} \cdot \frac{v}{w} + 
\sum_{g \geq 1}\frac{B_{2g} \cdot \Li_{3-2g}(e^{2\pi i v/w})}{2g \cdot (2g-2)!} \cdot \Big(\frac{2\pi i t}{w} \Big)^{2g-2}. 
\]
\item When $v=0$, we have 
\[
\log T_0(0, w, t) \sim \frac{1}{12}\log\Big(\frac{-w}{t} \Big)
-\sum_{g \geq 2}\frac{B_{2g} \cdot B_{2g-2}}{2g \cdot (2g-2) \cdot (2g-2)!} \cdot \Big(\frac{2\pi i t}{w} \Big)^{2g-2}. 
\]
\end{enumerate}
\end{prop}
\begin{proof}
The first assertion follows from \cite[Equation (43)]{DTRHcon}; the second assersion follows from \cite[Equation (49)]{DTRHcon}. 
\end{proof}

Comparing Proposition \ref{prop:Tasymp} and the equation (\ref{eq:GWpotential}), we obtain the following theorem: 
\begin{thm} \label{thm:tauasymp}
The tau function (\ref{eq:taudef}) has the following asymptotic expansion as $t \to 0$: 
\begin{equation} \label{eq:tauasymp}
\begin{aligned}
&\quad\log \tau^+_j(\underline{v}, w, t) \\
&\sim -\frac{\chi_X}{2} \cdot \Big(
\frac{1}{12}\log\Big(\frac{-w}{t} \Big)
-\sum_{g \geq 2}\frac{B_{2g} \cdot B_{2g-2}}{2g \cdot (2g-2) \cdot (2g-2)!} \cdot \Big(\frac{2\pi i t}{w} \Big)^{2g-2}
\Big) \\
&\quad + \sum_{\beta \in B} n_{\beta} \Big(
\frac{i\pi}{12} \cdot \frac{\tilde{v}_\beta}{w} + 
\sum_{g \geq 1}\frac{B_{2g} \cdot \Li_{3-2g}(e^{2\pi i \tilde{v}_\beta/w})}{2g \cdot (2g-2)!} \cdot \Big(\frac{2\pi i t}{w} \Big)^{2g-2}
\Big), 
\end{aligned}
\end{equation}
where we put $\tilde{v}_\beta \coloneqq v_\beta+k(\beta)w$. 
The expressions (\ref{eq:GWpotential}) and (\ref{eq:tauasymp}) agree in positive degree parts, by setting 
\[
z_\beta=\frac{\tilde{v}_\beta}{w}, \quad \lambda = \frac{2\pi i t}{w}. 
\]
\end{thm}

\subsection{Line bundles with flat connections}
The goal of this subsection is to construct a line bundle with a flat connection on $U$ such that the tau function (\ref{eq:taudef}) gives rise to its flat section. We keep the notations and assumptions from the previous subsections. 

The proof of the following proposition is inspired by \cite{astt23, DTRHtau}: 

\begin{prop}\label{prop:localconnection}
\begin{enumerate}
\item There exists a line bundle $L_U$ on $U \times \bC^*$ such that the tau function (\ref{eq:taudef}) gives rise to its section. 
\item Let $L_{U, t_0}$ denote the restriction of the line bundle $L_U$ to the subset $U \times \{t_0\} \subset U \times \bC^*$ for $t_0 \in \bC^*$. Then, for any $t_0 \in \bC^*$, there exists a flat connection $\nabla_{U, t_0}$ on the line bundle $L_{U, t_0}$ such that the tau function $\tau(v_i, w, t_0)$ defines its flat section. 
\end{enumerate}
\end{prop}
\begin{proof}
(1) We shall define a 1-\v{C}ech cocycle on $U \times \bC^*$ defining a line bundle. For $U_1, U_2 \in \{U^\pm_j\}_{j \in J}$ with $U_1 \cap U_2 \neq \emptyset$, we define $g_{12} \colon U_1 \cap U_2 \to \bC^*$ to be 
\[
g_{12} \coloneqq \tau_1/\tau_2, 
\]
where $\tau_i \colon U_i \to \bC^*$ is the tau function (\ref{eq:taudef}) on the open subset $U_i$. Then it is clear that the data $g_{12}$ defines a 1-\v{C}ech cocycle and that the tau function (\ref{eq:taudef}) gives a section of the associated line bundle $L_U$. 

(2) Fix $t_0 \in \bC^*$. By abuse of notation, we denote the open cover $\{U^\pm_j\}_{j \in J}$ of $U \times \bC^*$ restricted to $U \times \{t_0\}$ by the same symbols. 

Let us consider the following $1$-form $\Theta_i$ on $U_i \in  \{U^\pm_j\}_{j \in J}$: 
\[
\Theta_i \coloneqq \sum_{k=1}^m 
\frac{\partial \log \Psi_{\beta_k^\vee}}{\partial t}(\underline{v}, w, t_0) \cdot dv_k
+\frac{\partial \log \Psi_{\delta^\vee}}{\partial t}(\underline{v}, w, t_0) \cdot dw. 
\]
By the equations (\ref{eq:vpartial}) and (\ref{eq:wpartial}), we have 
\begin{equation} \label{eq:taurelation}
d\log \tau_i (\underline{v}, w, t_0) = \Theta_{i}. 
\end{equation}
Now, let us take two open subsets $U_1, U_2 \in \{U^\pm_j\}_{j \in J}$ with $U_1 \cap U_2 \neq \emptyset$. 
By the equation (\ref{eq:taurelation}), we obtain 
\begin{align*}
\Theta_1
&=d\log \tau_1=d\log(g_{12} \cdot \tau_2) \\
&=d\log g_{12}+d\log \tau_2 \\
&=d\log g_{12}+\Theta_2, 
\end{align*}
i.e., we have 
\[
d\log g_{12}=\Theta_1 - \Theta_2 
\]
on the intersection $U_1 \cap U_2$. 
Therefore, the connection $d -\Theta_i$ on the trivial line bundle $\mcO_{U_i}$ glue to a connection $(L_{U, t_0}, \nabla_{U, t_0})$. 
Furthermore, the equation (\ref{eq:taurelation}) shows that the curvature $d\Theta_i=0$ and that the tau function gives its flat section. 
\end{proof}

\subsection{A global tau function}
Here, we will show that the line bundles with flat connections $(L_{U, t_0}, \nabla_{U, t_0})$ on open subsets $U$ glue to a global object on $\Stab_{\leq 1}(X)$. 
Let $\sigma_0 \in \Stab_{\leq 1}(X)$ be a stability condition, which is not general in the sense of the previous subsections.  Then one of the following holds: 
\begin{enumerate}
\item There exist $(\beta, n) \neq (\beta', n') \in B \times \bZ$ such that $\beta$ and $\beta'$ are linearly independent and $\ell_{\beta, n}=\ell_{\beta', n'}$. 

\item There exists $\beta \in B$ such that $\ell_{\beta, n}=\ell_\infty$ for any $n \in \bZ$. 
\end{enumerate}
Let $U_0 \subset \Stab_{\leq 1}(X)$ be an open neighbourhood of $\sigma_0$ such that $\pi|_{U_0} \colon U_0 \xrightarrow{\sim} \pi(U_0)$ is an isomorphism. 
Although $J(\rho)$ is no longer constant as we vary $\rho \in U_0$, 
the set $\{U^{\pm}_j\}_{j \in J(\sigma_0)}$ still defines an open cover of $U_0$. As in Proposition \ref{prop:localconnection}, we can construct a line bundle $L_{U_0}$ on $U_0$. 

Now, take a general $\sigma \in U_0$ which is sufficiently close to $\sigma_0$ and an open subset $\sigma \in U \subset U_0$. 
Then we have a natural inclusion $J(\sigma_0) \subset J(\sigma)$ and therefore the open cover $\fU_0=\{U^{\pm}_j\}_{j \in J(\sigma_0)}$ restricted to $U$ is a refinement of the cover $\fU=\{U^{\pm}_j\}_{j \in J(\sigma)}$ on $U$. 
Furthermore, the $1$-\v{C}ech cocycle $\{g_{jk}\}_{j, k \in J(\sigma)}$ gets sent to $\{g_{jk}\}_{j, k \in J(\sigma_0)}$ under the natural map 
\[
\check{H}^1(\fU, \mcO_U^*) \to \check{H}^1(\fU_0, \mcO_U^*). 
\]
Therefore, we have 
\[
L_{U_0}|_U \cong L_U. 
\]
Similarly, we have 
\[
\nabla_{U_0, t_0}|_{U} \cong \nabla_{U, t_0}
\]
for any $t_0 \in \bC^*$. 

From the above arguments, we obtain the following theorem: 
\begin{thm}\label{thm:globalconnection}
\begin{enumerate}
\item There exists a line bundle $L$ on $\Stab_{\leq 1}(X) \times \bC^*$ such that the tau function (\ref{eq:taudef}) gives rise to its section. 
\item Let $L_{t_0}$ denote the restriction of the line bundle $L$ to the subset $\Stab_{\leq 1}(X) \times \{t_0\} \subset U \times \bC^*$ for $t_0 \in \bC^*$. Then, for any $t_0 \in \bC^*$, there exists a flat connection $\nabla_{t_0}$ on the line bundle $L_{t_0}$ such that the tau function $\tau(v_i, w, t_0)$ defines its flat section. 
\end{enumerate}
\end{thm}

\section{Application: flopping contractions} \label{sec:flop}

\subsection{Geometry of flopping contractions}
Let $f \colon X \to \Spec R$ be a flopping contraction, where $X$ is a smooth threefold and $(R, m)$ is a three dimensional complete Gorenstein $\bC$-algebra with at worst terminal singularities. 
We assume that $C \coloneqq f^{-1}(m)_{\red}$ is an irreducible curve, hence isomorphic to $\bP^1$. 
Note that the scheme theoretic fiber $f^{-1}(m)$ may not be reduced. Indeed, we have $[f^{-1}(m)]=l_X[C]$ for some $1 \leq l_X \leq 6$ \cite{km92}. The invariant $l_X$ is called the \textit{length} of the flopping contraction $X \to \Spec R$. 
Furthermore, we have (cf. \cite{km92, reid}): 
\begin{itemize}
\item If $l_X \geq 2$, then the normal bundle $N_{C/X}$ is isomorphic to $\mcO_{C}(-3) \oplus \mcO_C(1)$. 
\item If $l_X=1$, then we have 
\[
R \cong \bC[x, y, z, w]/(x^2+y^2+z^2+w^{2k_X}). 
\]
for some integer $k_X$. In this case, the number $k_X$ is called the \textit{width} of $C$. 
\end{itemize}

\subsection{BPS invariants}
By Theorem \ref{thm:chiflop}, the threefold $X$ satisfies the $\chi$-independence, i.e., we have 
\[
n_{j[C]} \coloneqq \Omega(j[C], m\delta)=\Omega(j[C], m'\delta) 
\]
for any $j \in \bZ_{\geq 0}$ and $m, m' \in \bZ$. 
Furthermore, the BPS invariants satisfy the following properties. In particular, $X$ satisfies Assumption \ref{assump:BPS}. 

\begin{thm}[\cite{bkl, katz}]
\label{thm:BPSflop}
With the notations as above, we have: 
\begin{enumerate}
\item $n_{j[C]} \neq 0$ if and only if $1 \leq j \leq l_X$. 
\item When $l_X=1$, we have $n_{[C]}=k_X$. 
\end{enumerate}
\end{thm}

\subsection{Stability conditions}
We consider the following subcategory of $D^b(X)$: 
\[
\mcD \coloneqq \{
E \in D^b(X) \colon \Supp(E) \subset C
\}. 
\]
We call a stability condition $\sigma=(Z, \mcA)$ on $\mcD$ \textit{normalized} if it satisfies $Z(\delta)=-1$. 
Let $\Stab_n(\mcD)$ denote the space of normalized stability conditions on $\mcD$. 

\begin{thm}[\cite{hw23, tod08}]
\label{thm:stabflop}
Let $X \to \Spec R$ be a flopping contraction of an irreducible rational curve, let $l_X$ be its length. Then the forgetful map defines a regular covering map 
\begin{equation} \label{eq:covering}
\Stab_n(\mcD) \to \bC \setminus \mcH^{\aff}_{l_X},
\end{equation}
where $\mcH^{\aff}_{l_X}=\frac{1}{l_X}\bZ$ is naturally embedded into the complex plane $\bC$ as a subset of the real axis. 
\end{thm}

\begin{rmk}
\begin{enumerate}
\item It is still an open problem if the map (\ref{eq:covering}) is a universal cover. 
\item Shimpi \cite{shimpi} proved that the space $\Stab_n(\mcD)$ is connected. 
\end{enumerate}
\end{rmk}

\subsection{Tau functions}
Instead of the space $\Stab_{\leq 1}(X)$, we work over the space 
\[
M_{X} \coloneqq \bC \setminus \mcH^{\aff}_{l_X} 
\]
appearing in Theorem \ref{thm:stabflop}. 
Note that the space $M_X$ is independent of $X$, namely, we have 
$M_X \cong M_{Y}$ for any flopping contractions $X, Y$ of irreducible curves. 
Note also that we can define a tau function $\tau_X \colon M_X \times \bC^* \to \bC^*$ on $M_X$ by the same arguments as in Section \ref{sec:tau}.

To state the main result of this section, we prepare the following terminology: 
Let $M, M'$ be complex manifolds, $f \colon M \times \bC^* \to \bC$, $f' \colon M' \times \bC^* \to \bC$ be complex-valued functions. 
We say that the pairs $(M, f)$ and $(M, f')$ are \textit{isomorphic} if there exists a biholomorphic map $\phi \colon M \xrightarrow{\sim} M'$ such that we have 
\[
f = f' \circ (\phi \times \id_{\bC^*}). 
\]

\begin{thm} \label{thm:tauflop}
Let $X \to \Spec R$ and $Y \to \Spec S$ be flopping contractions of irreducible rational curves. Assume that $(M_X, \tau_X)$ and $(M_Y, \tau_Y)$ are isomorphic. Then the following assertions hold: 
\begin{enumerate}
\item We have $l_X=l_Y$. 
\item Assume further that $l_X=l_Y=1$. Then we also have $k_X=k_Y$. 
\end{enumerate}
\end{thm}
\begin{proof}
Suppose that $(M_X, \tau_X)$ and $(M_Y, \tau_Y)$ are isomorphic via a biholomorphic map $\phi \colon M_X \to M_Y$. 
Take $z \in M_X$ in the upper half plane. Then the corresponding BPS structure has central charge $Z$ with 
\[
Z(j[C]+m\delta)=jz-m. 
\]
Let us put 
\[
v_X \coloneqq \frac{z}{2\pi i}, \quad 
v_Y \coloneqq \frac{\phi(z)}{2\pi i}, \quad 
w \coloneqq -\frac{1}{2\pi i}. 
\]
Then we must have 
\[
\tau_X(v_X, w, t) = \tau_Y(v_Y, w, t) \colon \bC^* \to \bC^*. 
\]
In particular, the sets (\ref{eq:rays}) of active rays must agree. 
By Theorem \ref{thm:BPSflop} (1), the set of active rays for $X$ is given by 
\[
\pm \ell_{\infty}, \quad 
\pm \bR_{>0} \cdot \Big(v_X+\frac{n}{l_X} \Big), \quad n \in \bZ
\]
and similarly for $Y$. 
This implies that there exists an integer $m \in \bZ$ such that 
\begin{equation} \label{eq:lXY}
v \coloneqq l_X \cdot v_X = l_Y \cdot v_Y - m. 
\end{equation}
Moreover, the number of active rays between the rays $\bR_{>0} \cdot v$ and $\bR_{>0} \cdot (v-1)$ for the BPS structure on $X$ and that for the BPS structure on $Y$ must agree. Therefore, we have $l_X=l_Y$ proving the first assertion. 

Now, suppose that $l_X=l_Y=1$. Then the equation (\ref{eq:lXY}) becomes $v_X=v_Y+m$. 
By the definition (\ref{eq:taudef}) of the tau functions (and noting that we have $\chi_X=\chi_Y=2$), we obtain 
\[
T_0(v_X, w, t)^{n_{[C_X]}}=T_m(v_Y, w, t)^{n_{[C_Y]}}=T_0(v_X, w, t)^{n_{[C_Y]}}. 
\]
Combining it with Theorem \ref{thm:BPSflop} (2), we obtain 
\[
k_X=n_{[C_X]}=n_{[C_Y]}=k_Y
\]
as required. 

\end{proof}

\appendix

\section{Riemann--Hilbert problems} \label{app:DTRH}
Here, we review the Riemann--Hilbert problem associated to the Donaldson--Thomas theory formulated by Bridgeland \cite{DTRH}. 

\subsection{BPS structures} \label{app:BPSstr}
We first recall basic notions on BPS structures. 
\begin{defin}
A \textit{BPS structure} $(\Gamma, Z, \Omega)$ consists of: 
\begin{itemize}
\item A free abelian group $\Gamma \cong \bZ^{\oplus n}$ of finite rank, equipped with a skew symmetric form 
\[
\langle -, - \rangle \colon \Gamma \times \Gamma \to \bZ,  
\]

\item A group homomorphism $Z \colon \Gamma \to \bC$, 

\item A map of sets $\Omega \colon \Gamma \to \bQ$, 
\end{itemize}
satisfying the following conditions: 
\begin{enumerate}
\item \textit{Symmetry}: $\Omega(-\gamma)=\Omega(\gamma)$ for any $\gamma \in \Gamma$, 
\item \textit{Support property}: There exists a constant $C > 0$ such that 
\[
\Omega(\gamma) \neq 0 \Longrightarrow |Z(\gamma)| > C \cdot \|\gamma\|, 
\]
where  $\|-\|$ is a fixed norm on the vector space $\Gamma_\bR$.
\end{enumerate}

The group homomorphism is called the \textit{central charge}, and the rational numbers $\Omega(\gamma)$ are called the \textit{BPS invariants}. 
A class $\gamma \in \Gamma$ is called \textit{active} if $\Omega(\gamma) \neq 0$. 
\end{defin}

\begin{defin}
A BPS structure $(\Gamma, Z, \Omega)$ is called: 
\begin{enumerate}
\item \textit{integral} if $\Omega(\gamma) \in \bZ$ for any $\gamma \in \Gamma$, 
\item \textit{convergent} if there exists $R>0$ such that 
\[
\sum_{\gamma \in \Gamma} |\Omega(\gamma)|\cdot e^{-R|Z(\gamma)|} < \infty. 
\]
\item \textit{uncoupled} if $\langle \gamma_1, \gamma_2 \rangle=0$ for any active classes $\gamma_1, \gamma_2 \in \Gamma$. 
\end{enumerate}
\end{defin}

\subsubsection{Doubling construction} \label{app:double}
Given a BPS structure $(\Gamma, Z, \Omega)$, we can construct new BPS structures via the doubling construction. 

Let $\Gamma^\vee$ be the dual lattice of $\Gamma$. 
We introduce the doubled lattice $\Gamma_D=\Gamma \oplus \Gamma^\vee$ equipped with the following skew-symmetric bilinear pairing: 
\[
\langle (\gamma_1, \lambda_1), (\gamma_2, \lambda_2) \rangle \coloneqq
\langle \gamma_1, \gamma_2 \rangle+\lambda_1(\gamma_2)-\lambda_2(\gamma_1)
=\lambda_1(\gamma_2)-\lambda_2(\gamma_1)
\]
for $(\gamma_i, \lambda_i) \in \Gamma_D$.  

We extend the map $\Omega \colon \Gamma \to \bQ$ to $\Gamma_D$ by setting 
\[
\Omega(\gamma, \lambda)\coloneqq\begin{cases}
\Omega(\gamma) & (\lambda=0), \\
0 & (\lambda \neq 0). 
\end{cases}
\]
Then a tuple $(\Gamma_D, Z \oplus Z^\vee, \Omega)$ defines a BPS structure for any group homomorphism $Z^\vee \colon \Gamma^\vee \to \bC$, which we call a \textit{twisted double}. 
When $Z^\vee=0$, the BPS structure $(\Gamma_D, Z, \Omega)$ is called the \textit{doubled BPS structure}.

\subsection{Twisted torus}
Fix a BPS structure $(\Gamma, Z, \Omega)$. Let 
\[
\bT_+ \coloneqq \Hom_\bZ(\Gamma, \bC^*) \cong (\bC^*)^n
\]
be the algebraic torus. Its coordinate ring is given by 
\[
\bC[\bT_+]=\bC[\Gamma] \cong \bC[y_1^\pm, \cdots, y_n^\pm]. 
\]
For a class $\gamma \in \Gamma$, we let $y_\gamma \in \bC[\bT_+]$ denote the corresponding character of $\bT_+$. 
We equip $\bT_+$ with a Poisson structure induced by the skew symmetric pairing $\langle -, - \rangle$: 
\[
\{y_\alpha, y_\beta\} \coloneqq \langle \alpha, \beta \rangle \cdot y_\alpha \cdot y_\beta. 
\]

The \textit{twisted torus} $\bT=\bT_-$ is a torsor over $\bT_-$ defined as 
\[
\bT_- \coloneqq \{g \colon \Gamma \to \bC^* : 
g(\gamma_1+\gamma_2)=(-1)^{\langle\gamma_1, \gamma_2 \rangle}\cdot g(\gamma_1)\cdot g(\gamma_2)
\}. 
\]
For a class $\gamma \in \Gamma$, we let $x_\gamma \colon \bT_- \to \bC^*$ denote the \textit{twisted character} defined as: 
\[
x_\gamma(g) \coloneqq g(\gamma) \in \bC^*, \quad 
g \in \Hom_\bZ(\Gamma, \bC^*). 
\] 
The coordinate ring of $\bT_-$ is described as follows: 
\[
\bC[\bT_-]=\bigoplus_{\gamma \in \Gamma} \bC \cdot x_\gamma, \quad 
x_{\gamma_1} \cdot x_{\gamma_2}
=(-1)^{\langle\gamma_1, \gamma_2 \rangle}
x_{\gamma_1+\gamma_2}. 
\]


\subsection{Riemann--Hilbert problems}
Let $(\Gamma, Z, \Omega)$ be an integral, convergent, uncoupled BPS structure. 

For a complex number $z \in \bC^*$, a half line $\ell=\bR_{>0} \cdot z$ is called a ray. 
A ray $\ell \subset \bC^*$ is called \textit{active} if there exists an active class $\gamma \in \Gamma$ such that $Z(\gamma) \in \ell$. Otherwise, $\ell$ is called \textit{non-active}. 
Fix an accute sector $\Delta \subset \bC^*$ bounded by non-active rays. 
We define the \textit{BPS automorphism} $\bS(\Delta)$ to be a partially defined automorphism of the twisted torus $\bT$, acting on twisted characters as follows: 
\[
\bS(\Delta)^*(x_\beta) \coloneqq x_\gamma \cdot
\prod_{Z(\gamma) \in \Delta}(1-x_{\gamma})^{\Omega(\gamma)\langle \beta, \gamma\rangle}. 
\]
As we assume that the BPS structure $(\Gamma, Z, \Omega)$ is integral, convergent, and uncoupled, $\bS(\Delta)$ is well-defined on a non-empty analytic open subset of $\bT$ (see \cite[Appendix B]{DTRH} and \cite[Proposition 2.2]{DTRHcon} for more details). 

For a ray $\ell \subset \bC^*$, we denote by 
\[
\bH_\ell \coloneqq \{ 
a \cdot b \in \bC^* : a \in \ell, \Real(b)>0
\}
\]
the half plane centered at the ray $\ell$. 
For a function $F \colon \bH_\ell \to \bT_+$ and a class $\gamma \in \Gamma$, we use the following notation:  
\[
F_\gamma(t) \coloneqq y_\gamma (F(t)). 
\]

In \cite{DTRH},Bridgeland formulated the Riemann--Hilbert problem associated to the BPS structure $(\Gamma, Z, \Omega)$, which depends on an element $\xi \in \bT$ called a \textit{constant term}. 
In this paper, we only consider a trivial constant term $\xi \in \bT$, that is, $\xi(\gamma)=1$ for any $\gamma \in \Gamma$. Then the problem becomes as follows: 


\begin{prob}
\label{prob:RH}
Let $(\Gamma, Z, \Omega)$ be an integral, convergent, uncoupled BPS structure. 
For each non-active ray $\ell \subset \bC^*$, we seek for a holomorphic function $\Phi_\ell \colon \bH_\ell \to \bT$ satisfying the following conditions: 

\begin{enumerate}
\item[(RH1)] \label{RH1} Let $\Delta \subset \bC^*$ be an accute sector with non-active boundary rays $\ell_1, \ell_2$ taken in clockwise order. Then we have 
\[
\Phi_{\ell_1}=\bS(\Delta) \circ \Phi_{\ell_2}(t)
\]
for all $t \in \bH_{\ell_1} \cap \bH_{\ell_2}$ with $0 < |t| \ll 1$. 

\item[(RH2)] \label{RH2} For each non-active ray $\ell \subset \bC^*$ and each class $\gamma \in \Gamma$, we have 
\[
\exp(Z(\gamma)/t) \cdot \Phi_{\ell, \gamma}(t) \to \xi(\gamma)
\]
as $t \to 0$ in the half plane $\bH_\ell$. 

\item[(RH3)] \label{RH3} For any non-acive ray $\ell \subset \bC^*$ and a class $\gamma \in \Gamma$, there exists $k >0$ such that 
\[
|t|^{-k} < |\Phi_{\ell, \gamma}(t)| < |t|^k
\] 
for any $t \in \bH_\ell$ with $|t| \gg 0$. 
\end{enumerate}
\end{prob}

\begin{rmk}
We will also use functions $\Psi \colon \bH_\ell \to \bT_+$ defined by the formula: 
\[
\Psi(t)=\exp(Z/t) \cdot \Phi(t). 
\]
For a class $\gamma \in \Gamma$, we then have 
\[
\Psi_{\ell, \gamma}(t) 
\coloneqq y_\gamma(\Psi(t)) 
=\exp(Z(\gamma)/t) \cdot \Phi_{\ell, \gamma}(t). 
\]
\end{rmk}

A class $\gamma \in \Gamma$ is called \textit{null} if it satisfies $\langle\alpha, \gamma \rangle=0$ for any active class $\alpha \in \Gamma$. 
A solution to Problem \ref{prob:RH} satisfies the following properties if it exists:  
\begin{prop}[{\cite[Proposition 2.5]{DTRHcon}}] \label{prop:unique}
Problem \ref{prob:RH} has at most one solution. 
In particular, we have the following reflection property: 
\begin{equation} \label{appeq:refl}
\Psi_{-\ell, -\gamma}(-t)=\Psi_{\ell, \gamma}(t). 
\end{equation}

Furthermore, it satisfies 
\[
\Psi_{\ell, \gamma}(t) 
=1
\]
for any null class $\gamma \in \Gamma$ and a non-active ray $\ell \subset \bC^*$. 
\end{prop}

\section{Bridgeland stability conditions} \label{app:stab}
Here, we recall basic facts about stability conditions. We refer the readers to \cite{bri07} for more details. 

\subsection{General definitions and properties}
Let $\mcD$ be a triangulated cateory, and let $K(\mcD)$ denote its Grothendieck group. We fix a free abelian group $\Gamma$ of finite rank and a group homomorphism 
\[
\cl \colon K(\mcD) \to \Gamma. 
\]
Then a \textit{stability condition} on $\mcD$ (with respect to $(\Gamma, \cl)$) is a pair $(Z, \mcA)$ consisting of: 
\begin{itemize}
\item a group homomorphism $Z \colon \Gamma \to \bC$, called a \textit{central charge}, 
\item the heart $\mcA \subset \mcD$ of a bounded t-structure on $\mcD$, 
\end{itemize}
satisfying the three axioms called the \textit{positivity}, the \textit{Harder--Narasimhan,} and the \textit{support} properties. 

Let $\Stab(\mcD)$ denote the set of all stability conditions on $\mcD$, with respect to $(\Gamma, \cl)$. By \cite{bri07}, there is a natural topology on $\Stab(\mcD)$ such that the forgetful map 
\begin{equation} \label{eq:forg}
\pi \colon \Stab(\mcD) \to \Hom(\Gamma, \bC) 
\end{equation}
is a local homeomorphism. In particular, $\Stab(\mcD)$ has a complex structure.

\subsection{Stability conditions on Calabi--Yau threefolds}
Let $X$ be a Calabi--Yau threefold. Let $\Coh_{\leq 1}(X)$ be the abelian category of coherent sheaves of dimension less than or equal to $1$, and $D^b(\Coh_{\leq 1}(X))$ be its bounded derived category. 
We fix a lattice $\Gamma \coloneqq H_2(X, \bZ) \oplus H_0(X, \bZ)$ and a group homomorphism 
\[
\cl \coloneqq (\ch_2, \ch_3) \colon K(D^b(\Coh_{\leq 1}(X))) \to \Gamma. 
\]
We let $\Stab_{\leq 1}(X) \coloneqq \Stab(D^b(\Coh_{\leq 1}(X)))$ denote the space of stability conditions on $D^b(\Coh_{\leq 1}(X))$ with respect to the above lattice $(\Gamma, \cl)$. Note that we have $(Z_H, \Coh_{\leq 1}(X)) \in \Stab_{\leq 1}(X)$ for any ample divisor $H$, where 
\[
Z_H(\beta, m\delta) \coloneqq -m + i \cdot H.\beta 
\]
(recall that we denote by $\delta \in H_0(X, \bZ)$ the class of a point). 
Therefore, $\Stab_{\leq 1}(X)$ is a non-empty complex manifold.

\section{BPS invariants} \label{app:chi-indep}
Let $X$ be a Calabi--Yau threefold, $\sigma \in \Stab_{\leq 1}(X)$ be a stability condition. For each class $(\beta, m \delta) \in H_2(X, \bZ) \oplus H_6(X, \bZ)$, we let $\Omega(\beta, m\delta) \in \bQ$ denote the \textit{BPS invariant} (also know as the \textit{generalised Donaldson--Thomas invariant}) counting $\sigma$-semistable objects of class $(\beta, m\delta)$ \cite{js}. 
By \cite[Theorem 6.16]{js} and \cite[Theorem 4.9]{opt}, $\Omega(\beta, m\delta)$ is independent of the choice of a stability condition $\sigma$. 

\begin{defin}
We say that $X$ satisfies the \textit{$\chi$-independence} if we have 
\[
\Omega(\beta, m\delta)=\Omega(\beta, m'\delta)
\]
for any $\beta \in H_2(X, \bZ) \setminus \{0\}$ and $m, m' \in \bZ$. 
\end{defin}
The $\chi$-independence property plays a key role in the Riemann--Hilbert problem. The goal of this section is to explain that it holds for a broad class of Calabi--Yau threefolds, namely,  all smooth projective Calabi--Yau threefolds and all flopping contractions. 

\subsection{Projective case}
Assume that $X$ is projective. The $\chi$-independence is proved by relating the BPS invariants with the other curve counting invariants: Gromov--Witten (GW) and stable pairs (PT) invariants. 
The \textit{GW/PT correspondence} \cite{mnop}, \cite[Conjecture 3.2]{pt} had been a central conjecture in the field. Motivated by this, Pandharipande--Thomas \cite[Conjecture 3.14]{pt} formulated the \textit{strong rationality conjecture} for the PT invariants. They are related to the $\chi$-independence of the BPS invariants as follows: 
\begin{equation} \label{eq:GW/PT/BPS}
\begin{aligned}
\mbox{GW/PT correspondence } &\Rightarrow 
\mbox{strong rationality for PT invariants } \\
&\Leftrightarrow 
\chi\mbox{-independence for BPS invariants}. 
\end{aligned}
\end{equation}
The first implication follows from the form of the GW/PT correspondence \cite[Conjecture 3.2]{pt}, while the second equivalence is \cite[Theorem 6.4]{tod12}. Thefore, the $\chi$-independence follows from the GW/PT correspondence, which has now been proved by Pardon: 
\begin{thm}\cite{pardon}
The GW/PT correspondence holds for any smooth projective Calabi--Yau threefold. In particular, the $\chi$-independence for the BPS invariants also hold. 
\end{thm}

\subsection{Flopping contractions}
Let $f \colon X \to \Spec R$ be a flopping contraction, where $X$ is a smooth threefold and $(R, m)$ is a three dimensional complete Gorenstein $\bC$-algebra with at worst terminal singularities. 
Here, we do not assume that the exceptional locus $C \coloneqq f^{-1}(m)_{\red}$ to be irreducible. 

Although $X$ is not projective in this case, the rigidity of the curve $C$ implies that the GW and the PT moduli spaces are compact \cite{bkl, katz}. 
Therefore, the GW and the PT invariants are well-defined and the implications (\ref{eq:GW/PT/BPS}) are still valid. 

\begin{thm} \label{thm:chiflop}
The GW/PT correspondence holds for any flopping contractions. In particular, the $\chi$-independence for the BPS invariants also hold. 
\end{thm}
\begin{proof}
By \cite[Subsection 2.6]{nm24} (see also p.34 in \textit{loc. cit.}), there exists a flat deformation 
\[
\fX \xrightarrow{g} \Spec \fR \to T
\]
for some Zariski open neighbourhood $T$ of $0 \in \bA^1$ such that 
\begin{itemize}
\item the central fiber $g_0 \colon \fX_0 \to \Spec \fR_0$ is isomorpic to $f \colon X \to \Spec R$. 
\item for $t \in T \setminus \{0\}$, the fiber $g_t \colon \fX_t \to \Spec \fR_t$ is a flopping contraction with exceptional locus a disjoint union of $(-1, -1)$-curves. 
\end{itemize}
Since the GW and the PT moduli spaces are all compact on $\fX_t$ for any $t \in T$, the GW and the PT invariants of $\fX_t$ do not change as we vary $t \in T$. 
Therefore, it is enough to prove the GW/PT correspondence for a contraction of a $(-1, -1)$-curve, which holds by \cite[Corollary 1.6]{localPT}. 
\end{proof}


\bibliographystyle{alpha}
\bibliography{math}

\begin{thebibliography}{MNOP06}

\bibitem[AMPP15]{ampp}
S.~Alexandrov, J.~Manschot, D.~Persson, and B.~Pioline.
\newblock Quantum hypermultiplet moduli spaces in {$\mcN=2$} string vacua: a
  review.
\newblock In {\em String-{M}ath 2012}, volume~90 of {\em Proc. Sympos. Pure
  Math.}, pages 181--211. Amer. Math. Soc., Providence, RI, 2015.

\bibitem[AP22]{ap}
S.~Alexandrov and B.~Pioline.
\newblock Conformal {TBA} for resolved conifolds.
\newblock {\em Ann. Henri Poincar\'e}, 23(6):1909--1949, 2022.

\bibitem[APP11]{app}
S.~Alexandrov, D.~Persson, and B.~Pioline.
\newblock Wall-crossing, {R}ogers dilogarithm, and the {QK}/{HK}
  correspondence.
\newblock {\em J. High Energy Phys.}, (12):027, i, 64, 2011.

\bibitem[ASTT23]{astt23}
M.~Alim, A.~Saha, J.~Teschner, and I.~Tulli.
\newblock Mathematical structures of non-perturbative topological string
  theory: from {GW} to {DT} invariants.
\newblock {\em Comm. Math. Phys.}, 2023.

\bibitem[BKL01]{bkl}
J.~Bryan, S.~Katz, and N.~C. Leung.
\newblock Multiple covers and the integrality conjecture for rational curves in
  {C}alabi-{Y}au threefolds.
\newblock {\em J. Algebraic Geom.}, 10(3):549--568, 2001.

\bibitem[Bri07]{bri07}
T.~Bridgeland.
\newblock Stability conditions on triangulated categories.
\newblock {\em Ann. of Math. (2)}, 166(2):317--345, 2007.

\bibitem[Bri19]{DTRH}
T.~Bridgeland.
\newblock Riemann-{H}ilbert problems from {D}onaldson-{T}homas theory.
\newblock {\em Invent. Math.}, 216(1):69--124, 2019.

\bibitem[Bri20]{DTRHcon}
T.~Bridgeland.
\newblock Riemann-{H}ilbert problems for the resolved conifold.
\newblock {\em J. Differential Geom.}, 2020.

\bibitem[Bri21]{geomDT}
T.~Bridgeland.
\newblock Geometry from {D}onaldson-{T}homas invariants.
\newblock In {\em Integrability, quantization, and geometry {II}. {Q}uantum
  theories and algebraic geometry}, volume 103.2 of {\em Proc. Sympos. Pure
  Math.}, pages 1--66. Amer. Math. Soc., Providence, RI, [2021] \copyright
  2021.

\bibitem[Bri24]{DTRHtau}
T.~Bridgeland.
\newblock Tau functions from {J}oyce structures.
\newblock {\em SIGMA Symmetry Integrability Geom. Methods Appl.}, 20:Paper No.
  112, 26, 2024.

\bibitem[Bri25]{britwistor}
T.~Bridgeland.
\newblock Joyce structures and their twistor spaces.
\newblock {\em Adv. Math.}, 462:Paper No. 110089, 40, 2025.

\bibitem[CLT25]{clt}
I.~Coman, P.~Longhi, and J.~Teschner.
\newblock From quantum curves to topological string partition functions {II}.
\newblock {\em Ann. Henri Poincar\'e}, 26(12):4271--4365, 2025.

\bibitem[CPT23]{cpt}
I.~Coman, E.~Pomoni, and J.~Teschner.
\newblock From quantum curves to topological string partition functions.
\newblock {\em Comm. Math. Phys.}, 399(3):1501--1548, 2023.

\bibitem[Dub96]{duv96}
B.~Dubrovin.
\newblock Geometry of {$2$}d topological field theories.
\newblock In {\em Integrable systems and quantum groups ({M}ontecatini {T}erme,
  1993)}, volume 1620 of {\em Lecture Notes in Math.}, pages 120--348.
  Springer, Berlin, 1996.

\bibitem[Dub99]{duv99}
B.~Dubrovin.
\newblock Painlev\'e{} transcendents in two-dimensional topological field
  theory.
\newblock In {\em The {P}ainlev\'e{} property}, CRM Ser. Math. Phys., pages
  287--412. Springer, New York, 1999.

\bibitem[HW23]{hw23}
Y.~Hirano and M.~Wemyss.
\newblock Stability conditions for 3-fold flops.
\newblock {\em Duke Math. J.}, 2023.

\bibitem[JS12]{js}
D.~Joyce and Y.~Song.
\newblock A theory of generalized {D}onaldson-{T}homas invariants.
\newblock {\em Mem. Amer. Math. Soc.}, 217(1020):iv+199, 2012.

\bibitem[Kat08]{katz}
S.~Katz.
\newblock Genus zero {G}opakumar-{V}afa invariants of contractible curves.
\newblock {\em J. Differential Geom.}, 79(2):185--195, 2008.

\bibitem[KM92]{km92}
S.~Katz and D.~R. Morrison.
\newblock Gorenstein threefold singularities with small resolutions via
  invariant theory for {W}eyl groups.
\newblock {\em J. Algebraic Geom.}, 1(3):449--530, 1992.

\bibitem[KS11]{ks11}
M.~Kontsevich and Y.~Soibelman.
\newblock Cohomological {H}all algebra, exponential {H}odge structures and
  motivic {D}onaldson-{T}homas invariants.
\newblock {\em Commun. Number Theory Phys.}, 5(2):231--352, 2011.

\bibitem[MNOP06]{mnop}
D.~Maulik, N.~Nekrasov, A.~Okounkov, and R.~Pandharipande.
\newblock Gromov-{W}itten theory and {D}onaldson-{T}homas theory. {I}.
\newblock {\em Compos. Math.}, 2006.

\bibitem[Mon22]{localPT}
S.~Monavari.
\newblock Double nested {H}ilbert schemes and the local stable pairs theory of
  curves.
\newblock {\em Compos. Math.}, 158(9):1799--1849, 2022.

\bibitem[NW24]{nm24}
N.~Nabijou and M.~Wemyss.
\newblock G{V} and {GW} invariants via the enhanced movable cone.
\newblock {\em Moduli}, 1:Paper No. e8, 38, 2024.

\bibitem[OPT22]{opt}
G.~Oberdieck, D.~Piyaratne, and Y.~Toda.
\newblock Donaldson-{T}homas invariants of abelian threefolds and {B}ridgeland
  stability conditions.
\newblock {\em J. Algebraic Geom.}, 31(1):13--73, 2022.

\bibitem[Par25]{pardon}
J.~Pardon.
\newblock Universally counting curves in {C}alabi--{Y}au threefolds.
\newblock {\em arXiv:2308.02948}, 2025.

\bibitem[PT09]{pt}
R.~Pandharipande and R.~P. Thomas.
\newblock Curve counting via stable pairs in the derived category.
\newblock {\em Invent. Math.}, 178(2):407--447, 2009.

\bibitem[Rei83]{reid}
M.~Reid.
\newblock Minimal models of canonical {$3$}-folds.
\newblock In {\em Algebraic varieties and analytic varieties ({T}okyo, 1981)},
  volume~1 of {\em Adv. Stud. Pure Math.}, pages 131--180. North-Holland,
  Amsterdam, 1983.

\bibitem[Sai83]{ksaito83}
K.~Saito.
\newblock Period mapping associated to a primitive form.
\newblock {\em Publ. Res. Inst. Math. Sci.}, 19(3):1231--1264, 1983.

\bibitem[Shi25]{shimpi}
P.~Shimpi.
\newblock Simple complexes on a flopped curve.
\newblock {\em arXiv:2508.06437}, 2025.

\bibitem[ST08]{st08}
K.~Saito and A.~Takahashi.
\newblock From primitive forms to {F}robenius manifolds.
\newblock In {\em From {H}odge theory to integrability and {TQFT}
  tt*-geometry}, volume~78 of {\em Proc. Sympos. Pure Math.}, pages 31--48.
  Amer. Math. Soc., Providence, RI, 2008.

\bibitem[Tod08]{tod08}
Y.~Toda.
\newblock Semistable objects in derived categories of {$K3$} surfaces.
\newblock In {\em Higher dimensional algebraic varieties and vector bundles},
  RIMS K\^oky\^uroku Bessatsu, B9, pages 175--188. Res. Inst. Math. Sci.
  (RIMS), Kyoto, 2008.

\bibitem[Tod12]{tod12}
Y.~Toda.
\newblock Stability conditions and curve counting invariants on {C}alabi-{Y}au
  3-folds.
\newblock {\em Kyoto J. Math.}, 52(1):1--50, 2012.

\end{thebibliography}

\end{document}